\documentclass[12pt,reqno]{amsart}
\usepackage{eurosym}
\usepackage{amsfonts}
\usepackage{amsmath}
\usepackage{tikz}
\usetikzlibrary{positioning,calc}
\usepackage{pgfplots}
\usepackage{float}
\usepackage{booktabs}
\usepackage{amssymb,latexsym}
\usepackage{enumerate}
\usepackage[bookmarksnumbered, colorlinks, plainpages]{hyperref}
\usepackage{amsbsy}
\usepackage{amscd}
\usepackage{graphicx}
\usepackage{epsfig}
\usepackage{tabularx}           % for tables
\usepackage[export]{adjustbox}  % for \ifoddpage command
\usepackage{fancyhdr}
\usepackage{changepage}
\usepackage{longtable}
\usepackage{subcaption}
\usepackage{epstopdf}
\usepackage{capt-of}
\usepackage{placeins}

\theoremstyle{plain}

\usepgfplotslibrary{colormaps}
\pgfplotsset{compat=1.18}
\theoremstyle{plain}
\newtheorem{theorem}{Theorem}[section]
\newtheorem{lemma}{Lemma}[section]
\newtheorem{corollary}{Corollary}[section]
\newtheorem{proposition}{Proposition}[section]

\theoremstyle{definition}

\newtheorem{example}{Example}[section]

\theoremstyle{remark}

\numberwithin{equation}{section}

\usepackage{amsthm}
\usepackage{placeins}

\providecommand{\tbl}[2]{\centering\caption{#1}#2}
\begin{document}
\date{}
\title{Divisibility and Quadratic Representations of Leonardo Numbers}
\author[M. Karag\"{o}z]{Muhammet KARAG\"{O}Z}
\address{\.{I}zmir Democracy University, Department of Mathematics\\
35140 Karaba\u{g}lar, \.{I}zmir, T\"{u}rkiye}
\email{muhammet.karagoz@idu.edu.tr}
\author[N. \"{O}zg\"{u}r]{N\.{I}HAL \"{O}ZG\"{U}R}
\address{\.{I}zmir Democracy University, Department of Mathematics\\
35140 Karaba\u{g}lar, \.{I}zmir, T\"{u}rkiye}
\email{nihal.ozgur@idu.edu.tr}
\date{}

\begin{abstract}
We investigate divisibility properties and certain quadratic representations of Leonardo numbers. For each fixed integer \(k\geq 2\), we derive explicit reductions and bounds for \(\gcd(\operatorname{Le}_{r-1},\operatorname{Le}_{kr-1})\) and classify the common integer shifts for which the associated gcd sequence is bounded, equivalently periodic. For each even \(r\geq 2\), we determine all positive integers \(k\) satisfying \(\operatorname{Le}_{r-1}\mid\operatorname{Le}_{kr-1}\) and establish the least period of the corresponding divisibility indicator. We identify all perfect-square Leonardo numbers and give a finite criterion, in terms of Fibonacci residues and Pisano periods, for primitive representations as sums of two positive squares. We also classify the representations for which the sum and positive difference of the coordinates are Leonardo numbers, and apply a modular-group algorithm to construct primitive two-square representations. Finally, we obtain explicit primitive representations of the infinite families \(\operatorname{Le}_{12t}\) and \(\operatorname{Le}_{12t+10}\), for \(t\geq 0\), by the quadratic form \(x^2+11y^2\).
\end{abstract}
\maketitle

\section{Introduction}
The Leonardo numbers $(\operatorname{Le}_n)_{n\geq0}$,
listed as sequence A001595 in the On-Line Encyclopedia
of Integer Sequences~\cite{oeis}, are defined by
\[
\operatorname{Le}_0=\operatorname{Le}_1=1,
\qquad
\operatorname{Le}_{n+2}
=\operatorname{Le}_{n+1}+\operatorname{Le}_n+1
\quad(n\geq0).
\]
They are related to the Fibonacci numbers
$(F_n)_{n\geq0}$, with $F_0=0$ and $F_1=1$, by
\begin{equation}\label{eq:leonardo-fibonacci}
\operatorname{Le}_n=2F_{n+1}-1.
\end{equation}
Despite this simple relation, the constant shift
changes the divisibility behavior, motivating
the study of greatest common divisors and
divisibility conditions for Leonardo numbers.
Various identities and properties of Leonardo
numbers have been investigated by Catarino
and Borges~\cite{CatarinoBorges2020}. Mandal and Mohan~\cite{MandalMohan2026} study
integral means of Fibonacci numbers along arithmetic
progressions, obtaining divisibility results and
density-zero estimates for the corresponding sets
of indices. Bicknell-Johnson~\cite{BicknellJohnson1990}
investigates divisibility and periodicity properties
of generalized Fibonacci sequences satisfying
$C_n=C_{n-1}+C_{n-2}+k$, which include the Leonardo
sequence as a special case. Chen and Pan~\cite{ChenPan} establish
boundedness and periodicity results for gcds
of shifted Horadam sequences with fixed
index differences. Their framework applies
to Leonardo numbers through $W_n=2F_{n+1}$
with shifts equal to $-1$.
Hieu, Spilker, and Thang~\cite{HieuSpilkerThang2022}
classify unbounded cases for
$\gcd(F_n+s,F_{n+a}+s)$ and prove periodicity
from the first index in the bounded cases.
Ta\c{s}demir and Erta\c{s}~\cite{TasdemirErtas2025}
present explicit gcd formulas for consecutive
Fibonacci and Lucas numbers shifted by $\pm4$.

In this paper, we investigate gcd sequences associated
with the indices $r-1$ and $kr-1$, whose difference $(k-1)r$ depends on $r$. For each fixed $k\geq2$, we determine
when the gcd sequence is unbounded under common
integer shifts and establish explicit bounds and
periods in the bounded cases
(see Theorem~\ref{thm:leonardo-shift-classification}).

For unshifted terms, we derive gcd
reductions and exact formulas for selected
multipliers. We consider fixed Leonardo divisors
$\operatorname{Le}_{r-1}$ with even $r\geq4$.
Using Fibonacci matrix orders modulo prime
powers, we characterize the multipliers $k$
satisfying
$\operatorname{Le}_{r-1}\mid\operatorname{Le}_{kr-1}$
(Theorem~\ref{thm:fixed-divisor-multipliers})
and determine the least period of the
corresponding divisibility indicator
(Corollary~\ref{cor:fixed-divisor-least-period}).
Thus, for unshifted terms, fixing $k$ gives
finitely many starting indices, whereas
fixing such a Leonardo divisor gives
infinitely many multipliers. We show that primes dividing no Leonardo
number have lower relative density at least
$1/4$
(Corollary~\ref{cor:leonardo-excluded-classes}).

We study how the arithmetic properties
of Leonardo numbers constrain their
representations by quadratic forms. Cohn~\cite{Cohn1964} classified square Fibonacci and Lucas numbers, and McDaniel~\cite{McDaniel1998} determined the square terms of \(2F_n+1\). Using Lucas congruences and quadratic residues, we classify all square Leonardo numbers (Theorem~\ref{thm:perfect-square-leonardo}). Corollary~\ref{cor:leonardo-primitive-quadratic-form} gives explicit primitive representations of \(\operatorname{Le}_{12t}\) and \(\operatorname{Le}_{12t+10}\) by \(x^2+11y^2\) for \(t\ge0\).

Related additive questions were studied by
Baczkowski and Keener~\cite{BaczkowskiKeener2026},
who proved that infinitely many Leonardo numbers
are not sums of two prime powers.
Our focus is on primitive representations
as sums of two positive squares.
For these representations, we derive an index
criterion involving Fibonacci residues and
Pisano periods, using the classical result
in~\cite[Proposition~5]{BusenhartEtAl2021}
(Theorem~\ref{thm:primitive-index-criterion}).
Somer's bound~\cite{Somer1990} restricts the
divisibility classes of each odd prime to at most
four per Pisano period. We refine this with
parity-dependent Legendre-symbol bounds and
an exact count under a maximal-period hypothesis
(Proposition~\ref{prop:leonardo-residue-count}).
We classify representations whose coordinate
sums and differences are Leonardo numbers
(Proposition~\ref{prop:leonardo-sum-difference})
and construct explicit primitive representations
using the modular-group algorithm of
\"Ozg\"ur~\cite{Ozgur2010}.

\section{Identities and Matrix Representations for Leonardo Numbers}
\label{sec:leonardo-identities}

Throughout the paper, $L_n$ denotes the
Lucas numbers, with $L_0=2$ and $L_1=1$.
We use standard Fibonacci--Lucas identities
as presented in~\cite{Koshy}.

We begin with a two-square identity that
follows from
\cite[Theorem~2.6]{AlpKocer2021}.
Our matrix proof uses a conjugation identity
that will be applied in
Section~\ref{sec:leonardo-modular-two-squares}.

\begin{proposition}
\label{prop:leonardo-two-squares}
For every integer $n\geq 1$,
\begin{equation}
\label{eq:leonardo-two-squares}
\frac{\operatorname{Le}_{2n}+1}{2}
=
\left(\frac{\operatorname{Le}_{n-1}+1}{2}\right)^2
+
\left(\frac{\operatorname{Le}_{n}+1}{2}\right)^2.
\end{equation}
Moreover, the integers
$(\operatorname{Le}_{n-1}+1)/2$ and
$(\operatorname{Le}_n+1)/2$ are relatively prime.
\end{proposition}

\begin{proof}
Let
\[
R=\begin{pmatrix}0&1\\-1&0\end{pmatrix},
\qquad
Q=\begin{pmatrix}1&1\\1&0\end{pmatrix}.
\]
For any
$B=\begin{pmatrix}a&b\\c&d\end{pmatrix}
\in\mathrm{SL}_2(\mathbb Z)$, we have
\cite{Fine1977,Ozgur2010}
\begin{equation}\label{eq:matrix-conjugation}
BRB^{-1}=
\begin{pmatrix}
-(ac+bd)&a^2+b^2\\
-(c^2+d^2)&ac+bd
\end{pmatrix}.
\end{equation}
Set $B_n=Q^n\operatorname{diag}(1,(-1)^n)$.
By the Fibonacci matrix identity,
$\det B_n=1$ and $B_nB_n^{\mathsf T}=Q^{2n}$.
Since $RB_n^{-1}=B_n^{\mathsf T}R$,
\[
B_nRB_n^{-1}=Q^{2n}R
=
\begin{pmatrix}
-F_{2n}&F_{2n+1}\\
-F_{2n-1}&F_{2n}
\end{pmatrix}.
\]
The first row of $B_n$ is
$(F_{n+1},(-1)^nF_n)$.
Comparing upper-right entries gives
$F_{2n+1}=F_{n+1}^2+F_n^2$
(a classical identity; see~\cite{Koshy}). The result follows from \eqref{eq:leonardo-fibonacci},
since consecutive Fibonacci numbers are coprime.
\end{proof}

The following identity gives a representation
of $4\operatorname{Le}_{2m}$ by the quadratic
form $X^2+11Y^2$.
\begin{proposition}
\label{prop:leonardo-quadratic-form}
For every integer $m\geq1$,
\begin{equation}
\label{eq:leonardo-quadratic-form}
4\operatorname{Le}_{2m}
=
\begin{cases}
(2F_{m+1}+F_m)^2+11F_m^2,
& \text{if }m\text{ is even},\\[2mm]
(2F_m-F_{m+1})^2+11F_{m+1}^2,
& \text{if }m\text{ is odd}.
\end{cases}
\end{equation}
In particular, for every integer $r\geq0$,
\begin{equation}
\label{eq:leonardo-four-r}
4\operatorname{Le}_{4r}
=F_{2r+3}^2+11F_{2r}^2.
\end{equation}
\end{proposition}

\begin{proof}
Put $a=F_m$, $b=F_{m+1}$, and
$\varepsilon=(-1)^m$.
By Cassini's identity for Fibonacci numbers,
$F_{n+1}F_{n-1}-F_n^2=(-1)^n$
\cite{Koshy},
$b^2-ab-a^2=\varepsilon$.
Using $F_{2m+1}=a^2+b^2$ and
\eqref{eq:leonardo-fibonacci}, we obtain
\[
\operatorname{Le}_{2m}
=(2+\varepsilon)a^2+\varepsilon ab
+(2-\varepsilon)b^2.
\]
Multiplying by $4$ and completing the square
for $\varepsilon=\pm1$ proves
\eqref{eq:leonardo-quadratic-form}.
Taking $m=2r$ and using
$2F_{2r+1}+F_{2r}=F_{2r+3}$ gives
\eqref{eq:leonardo-four-r} for $r\geq1$.
The case $r=0$ follows directly.
\end{proof}

\begin{corollary}
\label{cor:leonardo-primitive-quadratic-form}
For every integer $t\geq0$,
\begin{equation}
\label{eq:leonardo-primitive-quadratic-form}
\begin{aligned}
\operatorname{Le}_{12t}
&=\left(\frac{F_{6t+3}}2\right)^2
+11\left(\frac{F_{6t}}2\right)^2,
\qquad
\operatorname{Le}_{12t+10}
=\left(\frac{F_{6t+3}}2\right)^2
+11\left(\frac{F_{6t+6}}2\right)^2.
\end{aligned}
\end{equation}

In both representations, the coordinates are relatively prime integers. Each family provides infinitely many distinct
Leonardo numbers admitting primitive
representations by the quadratic form
$x^2+11y^2$.

\end{corollary}

\begin{proof}
The first identity follows from
\eqref{eq:leonardo-four-r} with $r=3t$.
For the second, take $m=6t+5$ in
\eqref{eq:leonardo-quadratic-form} and use
$2F_m-F_{m+1}=F_{m-2}$.

Since $F_n$ is even whenever $3\mid n$ \cite{Koshy},
all the displayed coordinates are integers.
Moreover, the classical Fibonacci gcd identity
gives
\(
\gcd(F_{6t+3},F_{6t})
=\gcd(F_{6t+3},F_{6t+6})=F_3=2.
\)
Dividing the corresponding Fibonacci numbers
by $2$ therefore gives relatively prime
coordinates in both representations.
\end{proof}

For instance, taking $t=1$ in
Corollary~\ref{cor:leonardo-primitive-quadratic-form}
gives
\(
\operatorname{Le}_{12}=465=17^2+11\cdot4^2
\)
and
\(
\operatorname{Le}_{22}=57313=17^2+11\cdot72^2.
\)
Both representations are primitive.

The following quadratic norm identity provides
congruence restrictions on the divisors of
Leonardo numbers.

\begin{proposition}
\label{prop:leonardo-cassini-congruence}
For every integer $n\geq0$,
\begin{equation}\label{eq:leonardo-prime-norm}
4L_{n+1}^2
=5(\operatorname{Le}_n+1)^2-16(-1)^n.
\end{equation}
In particular,
\begin{equation}\label{eq:leonardo-quadratic-congruence}
(4F_n+1)^2\equiv
\begin{cases}
-11\pmod{\operatorname{Le}_n},
& n\text{ even},\\
21\pmod{\operatorname{Le}_n},
& n\text{ odd}.
\end{cases}
\end{equation}
\end{proposition}

\begin{proof}
The Fibonacci--Lucas identity
$L_{n+1}^2-5F_{n+1}^2=4(-1)^{n+1}$
and \eqref{eq:leonardo-fibonacci} give
\eqref{eq:leonardo-prime-norm}.
Moreover,
\[
2L_{n+1}
=4F_n+\operatorname{Le}_n+1
\equiv4F_n+1\pmod{\operatorname{Le}_n}.
\]
Reducing \eqref{eq:leonardo-prime-norm}
modulo $\operatorname{Le}_n$ completes the proof.
\end{proof}

\section{Divisibility and Periodicity of Leonardo Numbers}
\label{sec:divisibility}

In this section, our arguments rely on the relation
\eqref{eq:leonardo-fibonacci} and classical
Fibonacci--Lucas identities. For $r\geq1$, put
$\varepsilon=(-1)^r$. We use the following
standard identities~\cite{Koshy}:

\begin{equation}\label{eq:gcd-classical-identities}
\begin{gathered}
L_r^2-5F_r^2=4\varepsilon,\
L_{2r}=5F_r^2+2\varepsilon,\\
F_{3r}=5F_r^3+3\varepsilon F_r.
\end{gathered}
\end{equation}
We also use the arithmetic-subsequence recurrence
\begin{equation}\label{eq:gcd-subsequence}
F_{v+4r}=L_{2r}F_{v+2r}-F_v
\qquad(v\geq0),
\end{equation}
which follows from the standard recurrence for
Fibonacci subsequences
\cite[Lemma~8]{ChenPan}.

We first establish a gcd identity for the shifted
Leonardo numbers $\operatorname{Le}_n+1$.

\begin{proposition}
\label{prop:shifted-leonardo-gcd}
For all integers $m,n\geq0$,
\[
\gcd(\operatorname{Le}_m+1,\operatorname{Le}_n+1)
=
\operatorname{Le}_{\gcd(m+1,n+1)-1}+1.
\]
In particular,
\(
m+1\mid n+1
\Longrightarrow\
\operatorname{Le}_m+1\mid\operatorname{Le}_n+1.
\)
\end{proposition}
\begin{proof}
Put $d=\gcd(m+1,n+1)$. By
\eqref{eq:leonardo-fibonacci} and the classical Fibonacci
gcd identity~\cite{Koshy},
\[
\begin{aligned}
\gcd(\operatorname{Le}_m+1,\operatorname{Le}_n+1)
&=2\gcd(F_{m+1},F_{n+1})
=2F_d=\operatorname{Le}_{d-1}+1.
\end{aligned}
\]
If $m+1\mid n+1$, then $d=m+1$, giving the
divisibility assertion.
\end{proof}

For instance, taking $m=99$ and $n=149$,
with $\gcd(100,150)=50$, gives
\[
\gcd(\operatorname{Le}_{99}+1,\operatorname{Le}_{149}+1)
=\operatorname{Le}_{49}+1=25172538050.
\]
The following lemma gives divisibility classes
for seven primes used in subsequent results.
The case $p=37$ illustrates the four-class
bound in Proposition~\ref{prop:leonardo-residue-count}.
\begin{lemma}
\label{lem:leonardo-small-primes}
For each row of the following table, $T$ is a period
of the Leonardo sequence modulo $p$, and
\[
p\mid\operatorname{Le}_n
\quad\Longleftrightarrow\quad
n\bmod T\in\mathcal R
\qquad(n\geq0).
\]
\[
\begin{array}{c|c|l}
p&T&\mathcal R\\ \hline
3  &8  &\{2,4,5\}\\
5  &20 &\{3,5,6,12\}\\
7  &16 &\{11\}\\
31 &30 &\{12,16\}\\
37 &76 &\{22,47,52,65\}\\
41 &40 &\{7,11\}\\
43 &88 &\{51,79\}
\end{array}
\]

\end{lemma}

\begin{proof}
For each prime $p$, iteration of the defining
recurrence modulo $p$ gives
\[
(\operatorname{Le}_T,\operatorname{Le}_{T+1})
\equiv(1,1)\pmod p,
\]
with zero residues precisely at the listed
indices in $0\leq n<T$.
The recurrence establishes both assertions.
\end{proof}
Building on the shifted-Horadam results of
Chen and Pan~\cite[Theorems~1 and~7]{ChenPan},
we determine the exact gcd values and least
positive period for consecutive Leonardo numbers.

\begin{proposition}
\label{prop:consecutive-leonardo-gcd}
For $n\geq0$, let
$g_n=\gcd(\operatorname{Le}_n,\operatorname{Le}_{n+1})$.
Then
\[
g_n=
\begin{cases}
3,&n\equiv4\pmod8,\\
5,&n\equiv5\pmod{20},\\
1,&\text{otherwise}.
\end{cases}
\]
The sequence $(g_n)_{n\geq0}$
has least positive period $40$.
\end{proposition}

\begin{proof}
Put $d=g_n$, $a=2F_{n+1}$, and $b=2F_{n+2}$.
By \eqref{eq:leonardo-fibonacci},
$a\equiv b\equiv1\pmod d$.
Cassini's identity gives
\[
a^2+ab-b^2
=4(F_{n+1}^2-F_nF_{n+2})
=4(-1)^n.
\]
Hence $d\mid4(-1)^n-1$, and so $d\mid3$
for even $n$ and $d\mid5$ for odd $n$.
The formula follows from
Lemma~\ref{lem:leonardo-small-primes}.

The formula has period $40$. If $T$ is any
positive period, $g_{4+T}=3$ and
$g_{5+T}=5$ imply $8\mid T$ and $20\mid T$,
respectively. Since $40\mid T$, the least
period is $40$.
\end{proof}

The divisibility result of
Bicknell-Johnson~\cite[Theorem~10]{BicknellJohnson1990}
applies to Leonardo numbers. Indeed, the classical
Fibonacci--Lucas identities give
\[
\operatorname{Le}_{a+2h}-\operatorname{Le}_a=
\begin{cases}
2F_hL_{a+h+1},&h\text{ even},\\
2L_hF_{a+h+1},&h\text{ odd}.
\end{cases}
\]
Consequently, $2h$ is a period of the Leonardo
sequence modulo $F_h$ when $h$ is even, and
modulo $L_h$ when $h$ is odd.

For a fixed index difference, the following bound specializes the results of Chen and Pan~\cite[Theorems~1 and~10]{ChenPan} to Leonardo numbers. We give a direct proof and an explicit period.

\begin{proposition}
\label{prop:leonardo-fixed-gap-gcd}
For $h\geq1$, put
\[
A_h=L_h-(-1)^h-1,\qquad
d_h(n)=\gcd(\operatorname{Le}_n,\operatorname{Le}_{n+h})
\quad(n\geq0).
\]
Then
\begin{equation}\label{eq:leonardo-fixed-gap-bound}
d_h(n)\mid4(-1)^nF_h^2-A_h.
\end{equation}
In particular, setting
\[
M_h=\operatorname{lcm}
(4F_h^2-A_h,\,4F_h^2+A_h),
\]
we have $d_h(n)\mid M_h$ for all $n\geq0$.
Thus $(d_h(n))$ is bounded and purely periodic,
with $\pi(M_h)$ as a period, where $\pi$
denotes the Pisano period.
\end{proposition}

\begin{proof}
Put $d=d_h(n)$ and
$U=2F_{n+1}$, $V=2F_{n+h+1}$,
$W=2F_{n+2h+1}$.
By \eqref{eq:leonardo-fibonacci},
$U\equiv V\equiv1\pmod d$.
The Fibonacci subsequence recurrence gives
$W=L_hV-(-1)^hU\equiv L_h-(-1)^h\pmod d$.
Combining this with Catalan's identity
$UW-V^2=4(-1)^nF_h^2$, we obtain
\[
4(-1)^nF_h^2
\equiv L_h-(-1)^h-1=A_h\pmod d,
\]
proving \eqref{eq:leonardo-fixed-gap-bound}.

Since $0<A_h\leq L_h\leq3F_h<4F_h^2$,
we have $M_h>0$ and $d_h(n)\mid M_h$.
Consequently,
\[
d_h(n)=\gcd(\operatorname{Le}_n,
\operatorname{Le}_{n+h},M_h).
\]
By \eqref{eq:leonardo-fibonacci} and Fibonacci
periodicity modulo $M_h$, this expression
has period $\pi(M_h)$.
\end{proof}

The Leonardo recurrence provides exact gcd
formulas for terms whose indices differ by two or three.

\begin{corollary}
\label{cor:leonardo-gaps-two-three}
For every integer $n\geq0$,
\[
\begin{aligned}
&\gcd(\operatorname{Le}_n,\operatorname{Le}_{n+2})
=\gcd(\operatorname{Le}_n,\operatorname{Le}_{n+3})
=
\begin{cases}
3,&n\equiv2\pmod8,\\
5,&n\equiv3\pmod{20},\\
1,&\text{otherwise}.
\end{cases}
\end{aligned}
\]
Both gcd sequences have least positive period $40$.
\end{corollary}

\begin{proof}
The recurrence gives
$\operatorname{Le}_{n+3}
=2\operatorname{Le}_{n+2}-\operatorname{Le}_n$.
Since every Leonardo number is odd,
\[
\begin{aligned}
\gcd(\operatorname{Le}_n,\operatorname{Le}_{n+3})
&=\gcd(\operatorname{Le}_n,\operatorname{Le}_{n+2})
=\gcd(\operatorname{Le}_{n+2},
       \operatorname{Le}_{n+3}).
\end{aligned}
\]
The formula follows from
Proposition~\ref{prop:consecutive-leonardo-gcd}
with index $n+2$.

The sequence has period $40$. If $T$ is any
positive period, the values at $n=2$ and $n=3$
imply $8\mid T$ and $20\mid T$, respectively.
Since $40\mid T$, the least period is $40$.
\end{proof}

We first record a congruence lemma for arbitrary
integer shifts. Its specialization below gives exact
gcd reductions for odd and even index multipliers.
Related Fibonacci identities and common-factor
problems appear in
\cite{Jennings1993,HernandezLuca2003}.

\begin{lemma}
\label{lem:shifted-subsequence-congruences}
For $b\in\mathbb Z$ and $\varepsilon\in\{-1,1\}$, define
\[
U_0^{(b,\varepsilon)}=0,\qquad
U_1^{(b,\varepsilon)}=1,\qquad
U_{j+2}^{(b,\varepsilon)}
=(5b^2+8\varepsilon)U_{j+1}^{(b,\varepsilon)}
-16U_j^{(b,\varepsilon)},
\qquad(j\geq0),
\]
and put
$C_j^{(b,\varepsilon)}
=U_{j+1}^{(b,\varepsilon)}+4\varepsilon U_j^{(b,\varepsilon)}$.
Let $r,m\geq1$ satisfy $m\mid2F_r-b$, and set
$\varepsilon=(-1)^r$. Writing $U_j=U_j^{(b,\varepsilon)}$
and $C_j=C_j^{(b,\varepsilon)}$, we have
\[
4L_r^2\equiv5b^2+16\varepsilon\pmod m
\]
and, for every $j\geq0$,
\begin{equation}\label{eq:shifted-subsequence-congruences}
\begin{aligned}
2\cdot4^jF_{(2j+1)r}&\equiv bC_j\pmod m,\\
4^jF_{2jr}&\equiv2bL_rU_j\pmod m.
\end{aligned}
\end{equation}
\end{lemma}

\begin{proof}
Put $t=5b^2+8\varepsilon$.
Since $2F_r\equiv b\pmod m$,
\eqref{eq:gcd-classical-identities} gives
$4L_r^2\equiv5b^2+16\varepsilon$ and
$4L_{2r}\equiv t\pmod m$.
The sequence $(C_j)$ satisfies the same recurrence
as $(U_j)$, with $C_0=1$ and $C_1=5b^2+12\varepsilon$.
Set $X_j=2\cdot4^jF_{(2j+1)r}$ and $Y_j=4^jF_{2jr}$.
By \eqref{eq:gcd-subsequence}, both satisfy
$Z_{j+2}=4L_{2r}Z_{j+1}-16Z_j$.
Moreover, $F_{3r}=5F_r^3+3\varepsilon F_r$ and
$F_{2r}=F_rL_r$ give
\[
X_0\equiv b,\quad X_1\equiv bC_1,\qquad
Y_0=0,\quad Y_1\equiv2bL_r\pmod m.
\]
The recurrence and initial values imply
\eqref{eq:shifted-subsequence-congruences}.
\end{proof}

\begin{theorem}
\label{thm:gcd-odd}
For $\varepsilon\in\{-1,1\}$, put
$C_j^{(\varepsilon)}=C_j^{(1,\varepsilon)}$, using the
notation of Lemma~\ref{lem:shifted-subsequence-congruences}.
Then, for every $r,j\geq1$, with
$\varepsilon=(-1)^r$,
\begin{equation}\label{eq:gcd-odd}
\gcd\bigl(\operatorname{Le}_{r-1},
          \operatorname{Le}_{(2j+1)r-1}\bigr)
=
\gcd\bigl(\operatorname{Le}_{r-1},
          C_j^{(\varepsilon)}-4^j\bigr).
\end{equation}
In particular,
\begin{equation}\label{eq:gcd-odd-divisibility}
\operatorname{Le}_{r-1}\mid
\operatorname{Le}_{(2j+1)r-1}
\quad\Longleftrightarrow\quad
\operatorname{Le}_{r-1}\mid
C_j^{(\varepsilon)}-4^j.
\end{equation}
\end{theorem}

\begin{proof}
Put $M=\operatorname{Le}_{r-1}=2F_r-1$.
Lemma~\ref{lem:shifted-subsequence-congruences}, with
$b=1$ and $m=M$, gives
\[
4^j\operatorname{Le}_{(2j+1)r-1}
\equiv C_j^{(\varepsilon)}-4^j\pmod M.
\]
Since $M$ is odd, taking gcds with $M$ proves
\eqref{eq:gcd-odd} and hence
\eqref{eq:gcd-odd-divisibility}.
\end{proof}

For fixed $j$, the second gcd argument
depends only on $j$ and the parity of $r$,
without evaluating
$\operatorname{Le}_{(2j+1)r-1}$.

\begin{theorem}
\label{thm:gcd-even}
For $\varepsilon\in\{-1,1\}$, put
$H_j^{(\varepsilon)}=U_j^{(1,\varepsilon)}$, using the
notation of Lemma~\ref{lem:shifted-subsequence-congruences}.
For $r,j\geq1$, put
$M=\operatorname{Le}_{r-1}$ and
$\varepsilon=(-1)^r$. Then
\begin{equation}\label{eq:gcd-even}
\gcd(M,\operatorname{Le}_{2jr-1})
=
\gcd\bigl(M,2L_rH_j^{(\varepsilon)}
-2^{2j-1}\bigr).
\end{equation}
In particular,
\begin{equation}\label{eq:gcd-even-divisibility}
M\mid\operatorname{Le}_{2jr-1}
\quad\Longleftrightarrow\quad
M\mid2L_rH_j^{(\varepsilon)}-2^{2j-1}.
\end{equation}
We also have
\begin{equation}\label{eq:gcd-even-obstruction}
\gcd(M,\operatorname{Le}_{2jr-1})
\mid
(5+16\varepsilon)
\bigl(H_j^{(\varepsilon)}\bigr)^2
-4^{2j-1}.
\end{equation}
If $M\mid\operatorname{Le}_{2jr-1}$, then
\begin{equation}\label{eq:gcd-even-necessary}
M\mid(5+16\varepsilon)
\bigl(H_j^{(\varepsilon)}\bigr)^2
-4^{2j-1}.
\end{equation}
\end{theorem}
\begin{proof}
Lemma~\ref{lem:shifted-subsequence-congruences}, with
$b=1$ and $m=M$, gives
\[
2^{2j-1}\operatorname{Le}_{2jr-1}
\equiv2L_rH_j^{(\varepsilon)}-2^{2j-1}\pmod M,
\qquad
4L_r^2\equiv5+16\varepsilon\pmod M.
\]
Since $M$ is odd, the first congruence proves
\eqref{eq:gcd-even} and
\eqref{eq:gcd-even-divisibility}. Let \(d\) be the greatest common divisor of \(M\) and
\(\operatorname{Le}_{2jr-1}\). Then we have
\[
2L_rH_j^{(\varepsilon)}\equiv 2^{2j-1}\pmod{d}.
\]
Squaring this congruence and using the second one, we obtain
\eqref{eq:gcd-even-obstruction}, and hence
\eqref{eq:gcd-even-necessary}.
\end{proof}

\medskip
\noindent\textit{Remark.}
The condition \eqref{eq:gcd-even-necessary}
is necessary but not sufficient. For example,
when $r=4$ and $j=2$, we have $M=5$,
$\varepsilon=1$, and $H_2^{(1)}=13$. Thus
\[
5\mid21\cdot13^2-4^3=3485,
\]
whereas
$5\nmid\operatorname{Le}_{15}=1973$.

These bounds give the following
finiteness result.

\begin{theorem}
\label{thm:gcd-finiteness}
For each fixed integer $k\geq2$, the set
\[
R_k=\{r\geq1:
\operatorname{Le}_{r-1}\mid\operatorname{Le}_{kr-1}\}
\]
is finite and computable. More precisely,
define
\begin{equation}\label{eq:gcd-bound}
B_k=
\begin{cases}
\displaystyle
\max_{\varepsilon\in\{-1,1\}}
\left|C_j^{(\varepsilon)}-4^j\right|,
& k=2j+1,\quad j\geq1,\\[3mm]
\displaystyle
\max_{\varepsilon\in\{-1,1\}}
\left|(5+16\varepsilon)
\bigl(H_j^{(\varepsilon)}\bigr)^2-4^{2j-1}\right|,
& k=2j,\quad j\geq1.
\end{cases}
\end{equation}
Then, for every $r\geq1$,
\(
\gcd\bigl(\operatorname{Le}_{r-1},
\operatorname{Le}_{kr-1}\bigr)\leq B_k.
\)
In particular,
\[
r\in R_k
\quad\Longrightarrow\quad
\operatorname{Le}_{r-1}\leq B_k
\quad\Longrightarrow\quad
F_r\leq\frac{B_k+1}{2}.
\]
\end{theorem}

\begin{proof}
The defining recurrences show that
$C_j^{(\varepsilon)}$ is odd for $j\geq0$
and $H_j^{(\varepsilon)}$ is odd for $j\geq1$.
Thus the integers appearing inside the absolute
values in \eqref{eq:gcd-bound} are odd and hence
nonzero. Theorems~\ref{thm:gcd-odd}
and~\ref{thm:gcd-even} therefore give the
stated uniform bound.

If $r\in R_k$, then
\[
2F_r-1=\operatorname{Le}_{r-1}\leq B_k.
\]
Since $F_r\to\infty$, only finitely many indices
satisfy this inequality. Each can be tested using
\eqref{eq:gcd-odd-divisibility} or
\eqref{eq:gcd-even-divisibility}, proving
computability.
\end{proof}

\begin{corollary}
\label{cor:gcd-first-multipliers}
For every integer $r\geq1$,
\(
\operatorname{Le}_{r-1}\mid
\operatorname{Le}_{2r-1}
\Longleftrightarrow\
r\in\{1,2,3\}.
\)
Equivalently, $R_2=\{1,2,3\}$.
\end{corollary}

\begin{proof}
By \eqref{eq:gcd-bound},
\(
B_2=\max\{|21-4|,|-11-4|\}=17.
\)
Hence $r\in R_2$ implies
$\operatorname{Le}_{r-1}\leq17$, so $r\leq6$.
The divisibility condition holds for $r=1,2,3$,
whereas
\(
5\nmid41,\
9\nmid109,\
15\nmid287.
\)
Thus $R_2=\{1,2,3\}$.
\end{proof}

\begin{example}
For $r=101$ and $j=3$, we have
$C_3^{(-1)}=97$. By
Theorem~\ref{thm:gcd-odd},
\[
\gcd(\operatorname{Le}_{100},
\operatorname{Le}_{706})
=\gcd(\operatorname{Le}_{100},33)=3.
\]

For $r=96$ and $j=2$, we have
$H_2^{(1)}=13$. Writing
$d=\gcd(\operatorname{Le}_{95},
\operatorname{Le}_{383})$,
Theorem~\ref{thm:gcd-even} gives
\[
d=\gcd(\operatorname{Le}_{95},26L_{96}-8),
\qquad
d\mid21\cdot13^2-4^3=3485.
\]
Since
$\gcd(\operatorname{Le}_{95},3485)=17$
and $26L_{96}-8\equiv0\pmod{17}$,
we obtain $d=17$.
\end{example}

The following congruences modulo $9$
and $49$ will be used to derive exact
gcd formulas for selected index multipliers.
\begin{proposition}
\label{prop:leonardo-exact-3-7}
For every integer $t\geq0$,
\begin{equation}\label{eq:leonardo-mod9-mod49}
\operatorname{Le}_{8t+5}\equiv-3\pmod9,
\qquad
\operatorname{Le}_{16t+11}\equiv-7\pmod{49}.
\end{equation}

In particular,
\(
3\mid\operatorname{Le}_{8t+5},
\
9\nmid\operatorname{Le}_{8t+5},
\)
and
\(
7\mid\operatorname{Le}_{16t+11},
\
49\nmid\operatorname{Le}_{16t+11}.
\)
No Leonardo number is
divisible by $49$.

\end{proposition}

\begin{proof}
Let $n$ be odd, put $N=\operatorname{Le}_n$,
and suppose that $p\mid N$ for
$p\in\{3,7\}$.
By \eqref{eq:leonardo-prime-norm},
\[
4L_{n+1}^2=5N^2+10N+21.
\]
Reducing modulo $p$ gives $p\mid L_{n+1}$.
Hence, modulo $p^2$,
\(
10N+21\equiv0\pmod{p^2}.
\)
Taking $p=3$ and $p=7$, respectively, we obtain
\(
N\equiv-3\pmod9,
\
N\equiv-7\pmod{49}.
\)
By Lemma~\ref{lem:leonardo-small-primes},
$3\mid\operatorname{Le}_{8t+5}$ and
$7\mid\operatorname{Le}_{16t+11}$.
Both indices are odd, proving
\eqref{eq:leonardo-mod9-mod49}.
The divisibility assertions follow from these
congruences and Lemma~\ref{lem:leonardo-small-primes}.
\end{proof}

A related approach using norm identities
to study Fibonacci residues appears in
Javaheri~\cite[Definition~4 and Lemma~6]{Javaheri2022}.
For Leonardo numbers,
\eqref{eq:leonardo-quadratic-congruence}
gives the following divisibility criterion
based on Jacobi symbols.

For an odd integer $d>1$, the notation
$\left(\frac{a}{d}\right)$ denotes the Jacobi symbol;
when $d$ is prime, it coincides with the Legendre symbol.

\begin{proposition}
\label{prop:leonardo-jacobi-obstruction}
Let $d>1$ be odd. If
\begin{equation}\label{eq:leonardo-jacobi-obstruction}
\left(\frac{-11}{d}\right)
=\left(\frac{21}{d}\right)=-1,
\end{equation}
then $d\nmid\operatorname{Le}_n$ for every $n\geq0$.
\end{proposition}

\begin{proof}
Suppose that $d\mid\operatorname{Le}_n$.
By \eqref{eq:leonardo-quadratic-congruence},
\[
(4F_n+1)^2\equiv
\begin{cases}
-11\pmod d,&n\text{ even},\\
21\pmod d,&n\text{ odd}.
\end{cases}
\]
Since both Jacobi symbols in
\eqref{eq:leonardo-jacobi-obstruction}
equal $-1$, neither right-hand side can be
a quadratic residue modulo $d$, a contradiction.
\end{proof}

\begin{corollary}
\label{cor:leonardo-excluded-classes}
Let \(
\begin{aligned}[t]
\mathcal B=\{&2,8,10,13,19,29,32,40,50,52,61,65,73,74,76,94,95,107,\\
&116,118,128,134,139,145,149,160,178,197,200,208\}.
\end{aligned}
\)

If a positive integer $d$ satisfies
$d\bmod231\in\mathcal B$, then
$d\nmid\operatorname{Le}_n$ for every $n\geq0$.
In particular, no prime $p\equiv13\pmod{231}$
divides a Leonardo number, and infinitely many
such primes exist.
\end{corollary}

\begin{proof}
Every residue class in $\mathcal B$ is coprime
to $231$. Since Leonardo numbers are odd,
we may assume that $d$ is odd.
Quadratic reciprocity for Jacobi symbols
\cite[Proposition~5.2.2]{IrelandRosen1990}
gives
\[
\left(\frac{-11}{d}\right)
=\left(\frac d{11}\right),
\qquad
\left(\frac{21}{d}\right)
=\left(\frac d3\right)\left(\frac d7\right).
\]
Both symbols equal $-1$ precisely when
\[
d\bmod11\in\{2,6,7,8,10\},
\qquad
d\bmod21\in\{2,8,10,11,13,19\}.
\]
By the Chinese remainder theorem, these
conditions hold precisely when
$d\bmod231\in\mathcal B$.
Proposition~\ref{prop:leonardo-jacobi-obstruction}
proves the exclusion.
Finally, Dirichlet's theorem
\cite{MontgomeryVaughan2006} guarantees
infinitely many primes congruent to
$13$ modulo $231$.
\end{proof}

The nondivisibility result also applies to
composite integers, even when their prime
factors individually divide Leonardo numbers.
For example, $17\mid\operatorname{Le}_{23}$ and
$23\mid\operatorname{Le}_{14}$, but
$391=17\cdot23\equiv160\pmod{231}$
divides no Leonardo number by
Corollary~\ref{cor:leonardo-excluded-classes}.
\medskip

The thirty classes in $\mathcal B$ are reduced
residue classes modulo $231$, with
$\varphi(231)=120$. By the prime number
theorem for arithmetic progressions
\cite{MontgomeryVaughan2006}, these classes
contain asymptotically one-quarter of all primes.
Consequently,
\[
\liminf_{x\to\infty}
\frac{
\#\{p\le x:\ p\text{ prime},\
p\nmid\operatorname{Le}_n\text{ for all }n\ge0\}
}{
\#\{p\le x:\ p\text{ prime}\}
}
\ge\frac14.
\]
Here $\#$ denotes the number of elements in a set.
This does not determine the existence or value
of the relative asymptotic density of the set
of primes dividing no Leonardo number.

\medskip
\noindent\textit{Remark.}
The condition in
Proposition~\ref{prop:leonardo-jacobi-obstruction}
is sufficient but not necessary. Indeed,
\[
6^2\equiv-11\pmod{47},\qquad
16^2\equiv21\pmod{47},
\]
yet $47$ divides no Leonardo number:
the Fibonacci sequence modulo $47$ has period
$32$, and none of its residues equals
$2^{-1}\equiv24\pmod{47}$.

\begin{proposition}
\label{prop:leonardo-excluded-primes}
For every integer $n\geq0$,
\(
11\nmid\operatorname{Le}_n,
\
13\nmid\operatorname{Le}_n.
\)
\end{proposition}

\begin{proof}
The Fibonacci sequence modulo $11$ has
period $10$, with residues
\[
0,1,1,2,3,5,8,2,10,1.
\]
Since $6$ does not occur,
\eqref{eq:leonardo-fibonacci} implies
\(
11\mid\operatorname{Le}_n
\iff F_{n+1}\equiv6\pmod{11},
\)
which is impossible. The assertion for
$13$ follows from
Corollary~\ref{cor:leonardo-excluded-classes}.
\end{proof}

\begin{corollary}
\label{cor:prime-divisors-mod11}
Let $n\geq2$ be even, and let $p$ be
a prime divisor of $\operatorname{Le}_n$.
Then
\[
p\equiv1,3,4,5,9\pmod{11}.
\]
\end{corollary}

\begin{proof}
Since $\operatorname{Le}_n$ is odd and
$p\neq11$ by
Proposition~\ref{prop:leonardo-excluded-primes},
the congruence
\eqref{eq:leonardo-quadratic-congruence}
and quadratic reciprocity give
\[
1=\left(\frac{-11}{p}\right)
=\left(\frac p{11}\right).
\]
The nonzero quadratic residues modulo $11$
are $1,3,4,5,9$, proving the assertion.
\end{proof}

\begin{proposition}
\label{prop:explicit-multiplier-gcds}
For $k\in\{3,5,11\}$ and $n\geq0$, put
\(
\gamma_n^{(k)}
=\gcd\bigl(\operatorname{Le}_n,
          \operatorname{Le}_{k(n+1)-1}\bigr).
\)
Then $\gamma_n^{(3)}=1$ for every $n\geq0$,
and hence $R_3=\{1,2\}$. Moreover,
\begin{equation}
\label{eq:leonardo-eleven-gcd}
\begin{aligned}
\gamma_n^{(5)}
&=
\begin{cases}
3,&n\equiv5\pmod8,\\
7,&n\equiv11\pmod{16},\\
1,&\text{otherwise},
\end{cases}
\qquad
\gamma_n^{(11)}
&=
\begin{cases}
5,&n\equiv3,5\pmod{20},\\
41,&n\equiv7,11\pmod{40},\\
1,&\text{otherwise}.
\end{cases}
\end{aligned}
\end{equation}
The sequences $(\gamma_n^{(3)})$,
$(\gamma_n^{(5)})$, and $(\gamma_n^{(11)})$
have least positive periods $1$, $16$, and
$40$, respectively. Furthermore,
\begin{equation}
\label{eq:leonardo-eleven-divisibility}
\operatorname{Le}_n\mid\operatorname{Le}_{11n+10}
\quad\Longleftrightarrow\quad
n\in\{0,1,3,7\},
\end{equation}
so that $R_{11}=\{1,2,4,8\}$.
\end{proposition}

\begin{proof}
Put $N=\operatorname{Le}_n$.
Taking $r=n+1$ and $j=1,2,5$ in
Theorem~\ref{thm:gcd-odd} gives
$\gamma_n^{(k)}=\gcd(N,D_k(n))$, where
\[
\begin{array}{c|rr}
k&n\text{ even}&n\text{ odd}\\ \hline
3 &11&13\\
5 &11&189\\
11&1463&322465
\end{array}
\]
and
\(
189=3^3\cdot7,\quad
1463=7\cdot11\cdot19,\quad
322465=5\cdot11^2\cdot13\cdot41.
\)

By Proposition~\ref{prop:leonardo-excluded-primes},
neither $11$ nor $13$ divides $N$.
For even $n\geq2$,
Corollary~\ref{cor:prime-divisors-mod11}
also excludes $7$ and $19$.
Thus $\gamma_n^{(k)}=1$ for
$k=3,5,11$ when $n$ is even;
the case $n=0$ follows from $N=1$.

For odd $n$, the factorizations give
\[
\gamma_n^{(3)}=1,\qquad
\gamma_n^{(5)}=\gcd(N,189),\qquad
\gamma_n^{(11)}=\gcd(N,205).
\]
Lemma~\ref{lem:leonardo-small-primes}
gives the divisibility classes for
$3$, $5$, $7$, and $41$, while
Proposition~\ref{prop:leonardo-exact-3-7}
excludes divisibility by $9$ and $49$
in the relevant classes. Within each formula in \eqref{eq:leonardo-eleven-gcd}, the congruence conditions are mutually exclusive.

The formulas give periods $1$, $16$,
and $40$. Since $\gamma_{11}^{(5)}=7$,
every period of $(\gamma_n^{(5)})$
is divisible by $16$. Similarly, the equalities
$\gamma_7^{(11)}=\gamma_{11}^{(11)}=41$
imply that any period $T$ satisfies
\[
T\bmod40\in
\{0,4\}\cap\{0,36\}=\{0\}.
\]
The least periods are therefore $1$, $16$, and $40$.

Since $\gamma_n^{(3)}=1$,
divisibility for $k=3$ holds exactly
when $N=1$, giving $R_3=\{1,2\}$.
For $k=11$, divisibility requires
$N=\gamma_n^{(11)}\in\{1,5,41\}$.
As
$\operatorname{Le}_0=\operatorname{Le}_1=1$,
$\operatorname{Le}_3=5$, and
$\operatorname{Le}_7=41$, these are
the only possible indices
$n\in\{0,1,3,7\}$.
All four satisfy
\eqref{eq:leonardo-eleven-gcd},
proving \eqref{eq:leonardo-eleven-divisibility}
and $R_{11}=\{1,2,4,8\}$.
\end{proof}

For example, taking $n=1003$ in
Proposition~\ref{prop:explicit-multiplier-gcds}
gives
$\gcd(\operatorname{Le}_{1003},\operatorname{Le}_{3011})=1$,
$\gcd(\operatorname{Le}_{1003},\operatorname{Le}_{5019})=7$,
and
$\gcd(\operatorname{Le}_{1003},\operatorname{Le}_{11043})=5$.
\medskip
We next extend the analysis to common integer
shifts, beyond the fixed-index-difference
setting of~\cite{ChenPan,DoThang2022}.

\begin{theorem}
\label{thm:leonardo-shift-classification}
Fix integers $k\geq2$ and $s$. For $r\geq1$, let
\[
G_r^{(k,s)}
=\gcd\bigl(\operatorname{Le}_{r-1}+s,
          \operatorname{Le}_{kr-1}+s\bigr),
\]
with $\gcd(0,0)=0$. Then
\[
\begin{aligned}
(G_r^{(k,s)})_{r\geq1}\text{ is bounded}
&\iff
(G_r^{(k,s)})_{r\geq1}
\text{ is periodic from }r=1\\
&\iff
s\neq1
\quad\text{and}\quad
(k,s)\notin\{(2,-1),(2,3)\}.
\end{aligned}
\]

For $s\neq1$, put $b=1-s$. For each
$\varepsilon\in\{-1,1\}$, write
$U_j=U_j^{(b,\varepsilon)}$ as in
Lemma~\ref{lem:shifted-subsequence-congruences}, and define
\begin{equation}
\label{eq:leonardo-shift-constants}
D_\varepsilon=
\begin{cases}
b\bigl(U_{j+1}+4\varepsilon U_j-4^j\bigr),
&k=2j+1,\\[2pt]
b\bigl((5b^2+16\varepsilon)U_j^2-4^{2j-1}\bigr)
&k=2j,
\end{cases}
\end{equation}
where $j=(k-1)/2$ when $k$ is odd and
$j=k/2$ when $k$ is even; in either case,
$j\geq1$.
In every bounded case, $D_1D_{-1}\neq0$ and
\begin{equation}
\label{eq:leonardo-shift-bound}
G_r^{(k,s)}\mid D_{(-1)^r},
\qquad
G_r^{(k,s)}\leq B_{k,s}:=\max\{|D_1|,|D_{-1}|\}.
\end{equation}
Moreover, if $M=\operatorname{lcm}(|D_1|,|D_{-1}|)>1$,
then $\pi(M)$ is a period of the sequence;
if $M=1$, the sequence is identically $1$.
For $s=1$, we have
$G_r^{(k,1)}=\operatorname{Le}_{r-1}+1$.
\end{theorem}

\begin{proof}
Put $b=1-s$, so that
\[
G_r^{(k,s)}=\gcd(2F_r-b,2F_{kr}-b).
\]
If $s=1$, the Fibonacci gcd identity gives
$G_r^{(k,1)}=2F_r$, which tends to infinity.

Assume $s\neq1$. Fix $r\geq1$ with
$d=G_r^{(k,s)}>0$, and put $\varepsilon=(-1)^r$.
Applying Lemma~\ref{lem:shifted-subsequence-congruences}
with $m=d$, we obtain
\[
\begin{cases}
b(U_{j+1}+4\varepsilon U_j-4^j)\equiv0\pmod d,
&k=2j+1,\\
b(2L_rU_j-2^{2j-1})\equiv0\pmod d,
&k=2j.
\end{cases}
\]
The odd case gives $d\mid D_\varepsilon$ directly.
In the even case, multiply by $2L_rU_j+2^{2j-1}$
and use $4L_r^2\equiv5b^2+16\varepsilon\pmod d$
to obtain the same conclusion.

We next determine when $D_\varepsilon$ can vanish.
For either sign $\varepsilon$, if $b$ is odd,
the recurrence gives $U_j\equiv1\pmod2$ for $j\geq1$.
Both parenthesized expressions in
\eqref{eq:leonardo-shift-constants} are odd,
so $D_\varepsilon\neq0$.

If $b$ is even, then $b^2\geq4$ and
$5b^2+8\varepsilon\geq12$.
Starting from $U_1>4U_0=0$, the recurrence gives
\[
U_{j+1}\geq12U_j-16U_{j-1}>8U_j>4U_j>0
\]
whenever $U_j>4U_{j-1}\geq0$.
Hence $U_{j+1}>8U_j$ and $U_j\geq4^{j-1}$ for $j\geq1$,
with the latter inequality strict for $j\geq2$.
For odd $k=2j+1$, we therefore have
\[
U_{j+1}+4\varepsilon U_j
\geq U_{j+1}-4U_j>4U_j\geq4^j,
\]
so $D_\varepsilon\neq0$.
For even $k=2j\geq4$, we similarly have
\[
(5b^2+16\varepsilon)U_j^2
\geq4U_j^2>4^{2j-1}.
\]
Finally, for $k=2$,
$D_\varepsilon=b(5b^2+16\varepsilon-4)$.
Since $b\neq0$, these observations give
\begin{equation}
\label{eq:leonardo-shift-constant-zeros}
D_\varepsilon=0
\iff
\varepsilon=-1,\quad k=2,\quad s\in\{-1,3\}.
\end{equation}

Suppose $(k,s)\notin\{(2,-1),(2,3)\}$.
If both gcd arguments were zero, then $F_r=F_{kr}$.
Since $F_1=F_2=1$ and the Fibonacci sequence is
strictly increasing from $F_2$ onward, this equality
can occur only when $r=1$ and $k=2$. In this case,
$b=2$ and $s=-1$, contrary to our assumption.
The gcd is therefore positive, and
\eqref{eq:leonardo-shift-bound} follows.

With $M=\operatorname{lcm}(|D_1|,|D_{-1}|)$, we have
\[
G_r^{(k,s)}=\gcd(2F_r-b,2F_{kr}-b,M).
\]
If $M>1$, replacing $r$ by $r+\pi(M)$ shifts
the Fibonacci indices by $\pi(M)$ and $k\pi(M)$,
respectively. Hence $\pi(M)$ is a period from $r=1$.
If $M=1$, the gcd is identically $1$.

Finally, let $k=2$ and $s\in\{-1,3\}$.
For odd $u\geq1$, put $r=2u+1$.
The Fibonacci--Lucas identities~\cite{Koshy} give
\[
F_r-1=F_{u+1}L_u,\qquad
F_r+1=F_uL_{u+1},\qquad
L_r-1=L_uL_{u+1}.
\]
Using $F_{2r}\pm1=L_r(F_r\pm1)\mp(L_r-1)$, we obtain
\[
\begin{aligned}
G_r^{(2,-1)}
&=2\gcd(F_r-1,L_r-1)\geq2L_u,\\
G_r^{(2,3)}
&=2\gcd(F_r+1,L_r-1)\geq2L_{u+1}.
\end{aligned}
\]
Both lower bounds tend to infinity as $u$ tends
to infinity through odd integers.
Since every periodic sequence is bounded,
the proof is complete.
\end{proof}

\begin{corollary}
\label{cor:shifted-leonardo-finiteness}
Let $k\geq2$ and $s\in\mathbb Z$ satisfy
$s\neq1$ and
$(k,s)\notin\{(2,-1),(2,3)\}$.
Then the set
\[
\mathcal R_{k,s}=
\left\{r\geq1:
\operatorname{Le}_{r-1}+s\neq0,\quad
\operatorname{Le}_{r-1}+s
\mid\operatorname{Le}_{kr-1}+s\right\}
\]
is finite and computable. Moreover,
every $r\in\mathcal R_{k,s}$ satisfies
\begin{equation}\label{eq:leonardo-shift-index-bound}
F_r\leq\frac{B_{k,s}+|1-s|}{2}.
\end{equation}
\end{corollary}

\begin{proof}
For $r\in\mathcal R_{k,s}$,
Theorem~\ref{thm:leonardo-shift-classification}
gives
\(
|\operatorname{Le}_{r-1}+s|
=G_r^{(k,s)}\leq B_{k,s}.
\)
By \eqref{eq:leonardo-fibonacci},
\[
2F_r\leq
|\operatorname{Le}_{r-1}+s|+|1-s|
\leq B_{k,s}+|1-s|.
\]
Since $F_r\to\infty$, only finitely many
indices satisfy this bound, and direct
divisibility checks determine
$\mathcal R_{k,s}$.
\end{proof}

For even $r\geq4$, the normalized subsequence
$u_j=F_{jr}/F_r$ satisfies
\[
u_0=0,\quad u_1=1,\quad
u_{j+2}=L_ru_{j+1}-u_j.
\]
For every $j\geq1$ and every prime
$p\mid\operatorname{Le}_{r-1}$,
\[
p\mid\operatorname{Le}_{jr-1}
\iff u_j\equiv1\pmod p.
\]
Related work on residues and Leonardo
periodicity appears in
\cite{Somer1991,OzcevikDertli2024}.
We extend the divisibility analysis to
prime powers.

Let
\[
A=Q=\begin{pmatrix}1&1\\1&0\end{pmatrix},
\qquad
D=2A-I=\begin{pmatrix}1&2\\2&-1\end{pmatrix},
\]
where $Q$ is the Fibonacci matrix from
Section~\ref{sec:leonardo-identities}.
The standard identity gives
\begin{equation}\label{eq:fixed-divisor-matrix}
A^m=
\begin{pmatrix}
F_{m+1}&F_m\\
F_m&F_{m-1}
\end{pmatrix}
=\frac{L_mI+F_mD}{2},
\qquad
\det(A^m)=(-1)^m
\quad(m\geq1).
\end{equation}
Thus $A^r\in\mathrm{SL}_2(\mathbb Z)$
for even $r$.

For $q>1$, let $\operatorname{ord}_q(A^r)$
denote the order of $A^r$ modulo $q$.
The classical results on Fibonacci matrix
orders~\cite{Wall1960,Robinson1963} give
\begin{equation}\label{eq:fibonacci-matrix-orders}
\operatorname{ord}_q(A)=\pi(q),
\qquad
\operatorname{ord}_q(A^r)
=\frac{\pi(q)}{\gcd(\pi(q),r)},
\end{equation}
where $\pi(q)$ denotes the Pisano period.
Indeed, $A^h\equiv I\pmod q$ is equivalent to
$(F_h,F_{h+1})\equiv(0,1)\pmod q$.

\begin{lemma}
\label{lem:prime-power-involutions}
Let $p$ be an odd prime and $a\geq1$.
Suppose that $C$ is a $2\times2$ integer
matrix with determinant $1$.
If $C^2\equiv I\pmod{p^a}$, then
$C\equiv I$ or $C\equiv-I\pmod{p^a}$,
where $I$ is the identity matrix.
\end{lemma}

\begin{proof}
Since $\det C=1$ and $C^2\equiv I\pmod{p^a}$,
\[
\det(C-I)+\det(C+I)=4,
\qquad
(C-I)(C+I)\equiv0\pmod{p^a}.
\]
As $p$ is odd, at least one of the two
matrices is invertible modulo $p^a$.
Multiplication by its inverse shows that
the other is zero modulo $p^a$, giving
$C\equiv\pm I\pmod{p^a}$.
\end{proof}

\begin{theorem}
\label{thm:fixed-divisor-multipliers}
Let $r\geq4$ be even, and write
\[
M=\operatorname{Le}_{r-1}
=\prod_{i=1}^{s}p_i^{a_i},
\qquad
h_i=\operatorname{ord}_{p_i^{a_i}}(A^r),
\]
where the $p_i$ are distinct primes and $a_i\geq1$.
For $h\geq1$, define
\[
S(h)=
\begin{cases}
\{\overline{1}\},&h\text{ odd},\\
\{\overline{1},\overline{h/2-1}\},&h\text{ even},
\end{cases}
\qquad S(h)\subseteq\mathbb Z/h\mathbb Z.
\]
Then, for every integer $k\geq1$,
\begin{equation}\label{eq:fixed-divisor-multipliers}
M\mid\operatorname{Le}_{kr-1}
\quad\Longleftrightarrow\quad
k\bmod h_i\in S(h_i)
\quad(1\leq i\leq s).
\end{equation}
\end{theorem}

\begin{proof}
Fix $q=p^a\mid M$ and put $B=A^r$.
Since $r$ is even, $\det B=1$, and
$2F_r\equiv1\pmod q$. Hence
\begin{equation}\label{eq:fixed-divisor-fibonacci}
q\mid\operatorname{Le}_{kr-1}
\quad\Longleftrightarrow\quad
F_{kr}\equiv F_r\pmod q.
\end{equation}

Under this congruence, the Fibonacci--Lucas
norm identity gives
$L_{kr}^2\equiv L_r^2\pmod q$.
We claim that
\begin{equation}\label{eq:fixed-divisor-traces}
L_{kr}\equiv\pm L_r\pmod q.
\end{equation}
If $p\nmid L_r$, the factors
$L_{kr}-L_r$ and $L_{kr}+L_r$
cannot both be divisible by $p$.
Thus one is invertible modulo $q$,
proving the claim.

If $p\mid L_r$, then
$4L_r^2=5(M+1)^2+16$ implies
$p\mid21$, so $p\in\{3,7\}$.
Since $r-1$ is odd,
Lemma~\ref{lem:leonardo-small-primes}
and Proposition~\ref{prop:leonardo-exact-3-7}
give $p^2\nmid M$, hence $q=p$.
Therefore
$L_{kr}\equiv L_r\equiv0\pmod q$,
which proves
\eqref{eq:fixed-divisor-traces}.

By \eqref{eq:fixed-divisor-matrix},
\[
B^k=\frac{L_{kr}I+F_{kr}D}{2},
\qquad
B^{-1}=\frac{L_rI-F_rD}{2}.
\]
As $q$ is odd, these identities and
\eqref{eq:fixed-divisor-fibonacci}--%
\eqref{eq:fixed-divisor-traces} give
\begin{equation}\label{eq:fixed-divisor-matrix-alternatives}
q\mid\operatorname{Le}_{kr-1}
\quad\Longleftrightarrow\quad
B^k\equiv B
\ \text{or}\
B^k\equiv-B^{-1}\pmod q.
\end{equation}
The converse follows by comparing
upper-right entries.

Let $h=\operatorname{ord}_q(B)$.
The first alternative is equivalent to
$k\equiv1\pmod h$, while the second is
equivalent to $B^{k+1}\equiv-I\pmod q$.
The latter is impossible if $h$ is odd.
If $h$ is even, $B^{h/2}$ is a nonidentity
involution, so
Lemma~\ref{lem:prime-power-involutions}
gives $B^{h/2}\equiv-I\pmod q$.
Consequently,
\[
B^{k+1}\equiv-I\pmod q
\quad\Longleftrightarrow\quad
k\equiv h/2-1\pmod h.
\]
Thus $k\bmod h\in S(h)$ is equivalent
to divisibility modulo $q$.
Applying this to every prime-power
factor of $M$ completes the proof.
\end{proof}

\begin{corollary}
\label{cor:fixed-divisor-least-period}
Under the hypotheses of
Theorem~\ref{thm:fixed-divisor-multipliers}, put
\begin{equation}\label{eq:fixed-divisor-global-period}
H=\operatorname{lcm}(h_1,\ldots,h_s)
=\operatorname{ord}_M(A^r)
=\frac{\pi(M)}{\gcd(\pi(M),r)}.
\end{equation}
Then the set
\[
\{k\geq1:M\mid\operatorname{Le}_{kr-1}\}
\]
is a union of at most $2^s$ residue classes
modulo $H$, including $k\equiv1\pmod H$,
and is therefore infinite.

Moreover, the divisibility indicator
\[
\delta_k=
\begin{cases}
1,&M\mid\operatorname{Le}_{kr-1},\\
0,&M\nmid\operatorname{Le}_{kr-1},
\end{cases}
\qquad(k\geq1),
\]
has least positive period $H$.
\end{corollary}

\begin{proof}
The identities in
\eqref{eq:fixed-divisor-global-period}
follow from the Chinese remainder theorem
and \eqref{eq:fibonacci-matrix-orders}.
By Theorem~\ref{thm:fixed-divisor-multipliers},
the divisibility condition holds in at most
two classes modulo each $h_i$, hence in at
most $2^s$ classes modulo $H$.
The class $k\equiv1\pmod H$ always satisfies
the condition, so the set is infinite and
$H$ is a period.

To prove minimality, let $\tau$ be any positive
period. Since $\delta_1=1$,
we have $\delta_{1+\tau}=\delta_{1+2\tau}=1$.
Fix $q=p_i^{a_i}$, and put
$B=A^r$ and $G=B^\tau$. By
\eqref{eq:fixed-divisor-matrix-alternatives},
\[
G,G^2\in\{I,-B^{-2}\}\pmod q.
\]
Working modulo $q$, if $G\neq I$, then
$G=-B^{-2}$.
Since $G$ is invertible and $G\neq I$,
we cannot have $G^2=G$; hence $G^2=I$.
Lemma~\ref{lem:prime-power-involutions}
then gives $G=-I$, so $B^2=I$.
Applying the same lemma again, we obtain $B=\pm I$,
contrary to $2F_r\equiv1\pmod q$,
since $F_r$ is the upper-right entry of $B$.

Thus $G\equiv I\pmod q$, so $h_i\mid\tau$
for every $i$. Consequently, $H\mid\tau$,
proving that $H$ is the least positive period.
\end{proof}

\medskip
\noindent\textit{Remark.}
For $r=2$, we have
$\operatorname{Le}_1=1$; hence every
positive multiplier satisfies the
divisibility condition and the indicator
has least period $1$.

\begin{example}
For three fixed Leonardo divisors,
Theorem~\ref{thm:fixed-divisor-multipliers}
gives the following local conditions:
\[
\begin{array}{c|c|c|c|c}
r&M=\operatorname{Le}_{r-1}&q&
h=\operatorname{ord}_q(A^r)&S(h)\\ \hline
8&41&41&5&\{1\}\\
10&109&109&54&\{1,26\}\\
20&13529&83&42&\{1,20\}\\
20&13529&163&82&\{1,40\}
\end{array}
\]
Each order $h$ can be verified by
$(A^r)^h\equiv I\pmod q$ and
$(A^r)^{h/\ell}\not\equiv I\pmod q$
for every prime $\ell\mid h$.
The first two divisibility indicators
have least periods $5$ and $54$.

For $\operatorname{Le}_{19}=13529=83\cdot163$,
since $\gcd(42,82)=2$, only the pairs
$(1,1)$ and $(20,40)$ are compatible.
The Chinese remainder theorem gives
\[
13529\mid\operatorname{Le}_{20k-1}
\iff k\equiv1,860\pmod{1722},
\]
with least indicator period $1722$.
Taking $k=860$ we get
$13529\mid\operatorname{Le}_{17199}$
without evaluating the Leonardo number.
\end{example}

\section{Quadratic Representations of Leonardo Numbers}
\label{sec:quadratic-representations}
We first determine the perfect-square terms,
then study primitive representations as sums
of two positive squares and construct explicit examples.
\subsection{Perfect Square Leonardo Numbers}
\label{sec:perfect-square}
\begin{theorem}
\label{thm:perfect-square-leonardo}
For $n,x\in\mathbb Z_{\geq0}$,
\(
\operatorname{Le}_n=x^2
\Longleftrightarrow\
(n,x)\in\{(0,1),(1,1),(4,3),(6,5)\}.
\)
\end{theorem}

\begin{proof}
Suppose that $\operatorname{Le}_n=x^2$ for
some $n>6$. We use
\eqref{eq:leonardo-fibonacci} and extend
the Fibonacci sequence to negative indices by
$F_{-j}=(-1)^{j+1}F_j$.

For even $h\geq2$, the Fibonacci--Lucas identity
\cite{Cohn1964,Morgan1983}
\(
F_{a+2h}+F_a=L_hF_{a+h}
\)
gives, for every odd positive integer $t$,
\begin{equation}\label{eq:square-reflection}
F_{a+2th}\equiv-F_a\pmod{L_h}.
\end{equation}

Let \(q\in\{3,11\}\) and let \(M>1\) be odd with \(M\equiv 2\pmod q\). By quadratic reciprocity~\cite{IrelandRosen1990},
\[
\left(\frac{-q}{M}\right)=\left(\frac{M}{q}\right)=\left(\frac{2}{q}\right)=-1.
\]
Thus \(-q\) is a quadratic nonresidue modulo \(M\). If \(q=3\), then \(3\nmid M\), so \(-27=-3\cdot 3^2\) is a quadratic nonresidue modulo \(M\).

The Lucas recurrence modulo $2$, $3$, and $11$
has periods $3$, $8$, and $10$, respectively.
Consequently,

\begin{equation}\label{eq:square-lucas-residues}
\begin{gathered}
3\nmid h\implies L_h\text{ is odd},\;
8\mid h\implies L_h\equiv2\pmod3,\\
10\mid h\implies L_h\equiv2\pmod{11}.
\end{gathered}
\end{equation}

We first show that
\begin{equation}\label{eq:square-index-exclusions}
n\not\equiv0,1,6,8,14\pmod{16},
\qquad
n\not\equiv4,14\pmod{20}.
\end{equation}
For the five classes modulo $16$, choose
$a=1,2,7,-7,-1$, respectively, so that
$F_a\in\{1,13\}$. For the two classes
modulo $20$, choose $a=5,-5$, respectively,
so that $F_a=5$.

In either case, $n+1-a=2h_0s$ for some
$s\geq1$, where $h_0=8$ or $10$, respectively.
Write $s=3^vu$ with $3\nmid u$, and put
$h=h_0u$ and $t=3^v$.
Then $h$ is even, $3\nmid h$, and $t$ is odd.
By \eqref{eq:square-reflection},
\[
x^2=2F_{n+1}-1
\equiv-2F_a-1\pmod{L_h}.
\]

For $h_0=8$, the right-hand side is
$-3$ or $-27$, while $L_h$ is odd and
$L_h\equiv2\pmod3$.
For $h_0=10$, it is $-11$, while
$L_h$ is odd and $L_h\equiv2\pmod{11}$.
In both cases, the quadratic-residue
conditions above lead to a contradiction,
proving \eqref{eq:square-index-exclusions}.

We complete the proof using fixed moduli. The Leonardo sequence has periods $6$ and $8$
modulo $8$ and $3$, respectively, with
the following repeating blocks:

\[
(1,1,3,5,1,7),
\qquad
(1,1,0,2,0,0,1,2).
\]
Since $\operatorname{Le}_n=x^2$ is odd,
we obtain
\(
n\equiv0,1,4\pmod6,
\
n\not\equiv3\pmod4.
\)
Hence
$n\equiv0,1,4,6,10\pmod{12}$.
Combining this with the exclusions modulo \(16\) in \eqref{eq:square-index-exclusions} we obtain
\begin{equation}\label{eq:square-candidates-48}
n\equiv4,10,12,13,18,25,28,34,36,37,42
\pmod{48}.
\end{equation}

Since $23\mid L_{12}=322$,
\eqref{eq:square-reflection} gives
\(
\operatorname{Le}_{v+24}
\equiv-\operatorname{Le}_v-2\pmod{23}.
\)
Thus $48$ is a period modulo $23$.
For the classes $12,13,25,34$ modulo $48$,
the corresponding Leonardo residues are
$5,17,20,5$, respectively, none of which
is a quadratic residue modulo $23$.
Removing these classes from
\eqref{eq:square-candidates-48}, we obtain
\[
n\equiv4,10,18,28,36,37,42\pmod{48}.
\]
In particular,
\begin{equation}\label{eq:square-candidates-8}
n\equiv2,4,5\pmod8.
\end{equation}

Finally, since $41\mid L_{10}=123$,
\eqref{eq:square-reflection} implies
\(
\operatorname{Le}_{v+20}
\equiv-\operatorname{Le}_v-2\pmod{41},
\)
so $40$ is a period modulo $41$.
For the remaining classes modulo $8$,
the relevant residues are
\[
\begin{array}{c|rrrrr}
 &\operatorname{Le}_r
 &\operatorname{Le}_{r+8}
 &\operatorname{Le}_{r+16}
 &\operatorname{Le}_{r+24}
 &\operatorname{Le}_{r+32}\\ \hline
r=2&3&13&38&14&9\\
r=4&9&14&38&13&3\\
r=5&15&15&38&12&38
\end{array}
\]
Only $9$ is a quadratic residue modulo $41$
among these entries. Thus
\(
n\equiv4\ \text{or}\ 34\pmod{40},
\)
which implies $n\equiv4$ or $14\pmod{20}$,
contrary to \eqref{eq:square-index-exclusions}.
Hence no Leonardo number with $n>6$
is a perfect square.

Finally,
\(
(\operatorname{Le}_0,\ldots,\operatorname{Le}_6)
=(1,1,3,5,9,15,25),
\)
which gives precisely the stated solutions.
\end{proof}

\subsection{Primitive Two-Square Representations}
\label{sec:leonardo-modular-two-squares}

We study primitive representations of the form
$\operatorname{Le}_n=x^2+y^2$, where
$x,y>0$ and $\gcd(x,y)=1$.
We establish existence criteria and use,
as one constructive method, the modular-group
algorithm of \"Ozg\"ur~\cite{Ozgur2010}
to obtain explicit representations.
We list one representation for every
qualifying index $2\leq n\leq150$.

\begin{lemma}
\label{lem:leonardo-mod-four}
For every integer $n\geq0$,
\[
\operatorname{Le}_n\equiv
\begin{cases}
1\pmod4,&n\equiv0,1\pmod3,\\
3\pmod4,&n\equiv2\pmod3.
\end{cases}
\]
\end{lemma}

\begin{proof}
The Fibonacci recurrence gives
$F_{k+3}\equiv F_k\pmod2$, so
$F_k$ is even precisely when $3\mid k$.
The assertion follows immediately from
$\operatorname{Le}_n=2F_{n+1}-1$.
\end{proof}

For each odd prime $p$, define
\(
\mathcal E_p=
\left\{
0\leq r<\pi(p):
2F_{r+1}\equiv1\pmod p
\right\},
\)
where $\pi(p)$ is the Pisano period modulo $p$.
By \eqref{eq:leonardo-fibonacci} and the periodicity
of Fibonacci numbers,
\begin{equation}\label{eq:primitive-forbidden-residues}
p\mid\operatorname{Le}_n
\quad\Longleftrightarrow\quad
n\bmod\pi(p)\in\mathcal  E_p.
\end{equation}

Somer~\cite{Somer1990} established the
four-occurrence bound for Fibonacci residues
modulo odd primes. We refine this result
using parity and Legendre symbols.
The equality case uses
Javaheri's norm-counting result
\cite[Lemma~3]{Javaheri2022}.

\begin{proposition}
\label{prop:leonardo-residue-count}
Let $p$ be an odd prime, and define
\[
e_p^{(j)}
=
\#\{r\in\mathcal E_p:r\equiv j\pmod2\},
\qquad j\in\{0,1\}.
\]
Then
\begin{equation}
\label{eq:leonardo-residue-count-bounds}
e_p^{(0)}
\leq 1+\left(\frac{-11}{p}\right),
\qquad
e_p^{(1)}
\leq 1+\left(\frac{21}{p}\right),
\end{equation}
where the symbols are Legendre symbols, with
$\left(\frac{0}{p}\right)=0$.
In particular, $|\mathcal E_p|\leq4$.

If, in addition,
\(
p\equiv2,3\pmod5\) and \(\pi(p)=2(p+1),
\)
then both inequalities in
\eqref{eq:leonardo-residue-count-bounds} are equalities.
In this case,
\begin{equation}
\label{eq:leonardo-residue-count-maximal}
|\mathcal E_p|
=
2+\left(\frac{-11}{p}\right)
 +\left(\frac{21}{p}\right).
\end{equation}
\end{proposition}

\begin{proof}
Put $T=\pi(p)$ and work over $\mathbb F_p$.
The recurrence map
$(a,b)\mapsto(b,a+b)$ is invertible,
so the $T$ states $(F_r,F_{r+1})$,
$0\leq r<T$, are distinct.
Cassini's identity gives
\begin{equation}\label{eq:leonardo-residue-state-norm}
F_r^2+F_rF_{r+1}-F_{r+1}^2
=(-1)^{r+1}.
\end{equation}
Comparing $r=0$ and $r=T$ shows that
$T$ is even.

If $r\in\mathcal E_p$, then $F_{r+1}=1/2$.
Substituting into
\eqref{eq:leonardo-residue-state-norm}
and setting $z=4F_r+1$ gives
\begin{equation}\label{eq:leonardo-residue-roots}
z^2=
\begin{cases}
-11,&r\text{ even},\\
21,&r\text{ odd}.
\end{cases}
\end{equation}
Each root $z$ determines the unique state
$\bigl((z-1)/4,1/2\bigr)$.
Since the states are distinct, each root
corresponds to at most one index of the
appropriate parity. As $z^2=c$ has
$1+\left(\frac{c}{p}\right)$ roots in
$\mathbb F_p$, the bounds in
\eqref{eq:leonardo-residue-count-bounds}
follow.

Now suppose that $p\equiv2,3\pmod5$
and $T=2(p+1)$. For $\varepsilon=\pm1$, let
\[
\mathcal C_\varepsilon
=\{(a,b)\in\mathbb F_p^2:
a^2+ab-b^2=\varepsilon\}.
\]
The change of variables
$(a,b)\mapsto(a+b/2,b/2)$ transforms
the defining equation into
$x^2-5y^2=\varepsilon$.
By Javaheri~\cite[Lemma~3]{Javaheri2022},
\(|\mathcal C_1|=|\mathcal C_{-1}|=p+1\).
These sets are disjoint, and
\eqref{eq:leonardo-residue-state-norm} places every Fibonacci
state in their union. Since \(T=2(p+1)\), the \(T\) distinct
Fibonacci states exhaust \(\mathcal C_1\cup\mathcal C_{-1}\)
(see also the proof of~\cite[Lemma~6]{Javaheri2022}).

For any root of $z^2=5+16\varepsilon$,
the state
\(
(a,b)=\bigl((z-1)/4,1/2\bigr)
\)
satisfies
\[
a^2+ab-b^2
=\frac{z^2-5}{16}=\varepsilon.
\]
Thus it belongs to $\mathcal C_\varepsilon$
and occurs in the Fibonacci period.
By \eqref{eq:leonardo-residue-state-norm},
its index is even for $\varepsilon=-1$
and odd for $\varepsilon=1$.
Hence every root in
\eqref{eq:leonardo-residue-roots}
corresponds to an index in $\mathcal E_p$.
Both bounds are therefore attained, giving
\eqref{eq:leonardo-residue-count-maximal}.
\end{proof}

The bound $|\mathcal E_p|\leq4$ is sharp.
By Lemma~\ref{lem:leonardo-small-primes},
the zero classes modulo $37$ are
$\{22,47,52,65\}$, with period $76$.
Since $22$ is a zero index but $26$ and
$60$ are not, neither $4$ nor $38$ is
a period. Every proper divisor of $76$
divides one of these numbers.
As $\operatorname{Le}_n=2F_{n+1}-1$ and
$2$ is invertible modulo $37$, the Leonardo
and Fibonacci sequences have the same periods.
Hence $\pi(37)=76$ and
$\mathcal E_{37}=\{22,47,52,65\}$,
so $|\mathcal E_{37}|=4$.
\medskip

We use these divisibility classes and the
classical primitive two-square criterion
to obtain the following characterization.

\begin{theorem}
\label{thm:primitive-index-criterion}
Let $n\geq2$ and put $N=\operatorname{Le}_n$.
There exist positive integers $x,y$ such that
\(
N=x^2+y^2,\ \gcd(x,y)=1,
\)
if and only if the following conditions hold:
\begin{enumerate}
\item $n\equiv0,1\pmod3$;
\item for every prime $p\equiv3\pmod4$
with $p^2\leq N$,
\(
n\bmod\pi(p)\notin\mathcal E_p.
\)
\end{enumerate}
\end{theorem}

\begin{proof}
Suppose that $N=x^2+y^2$ with $x,y>0$
and $\gcd(x,y)=1$. Since $N$ is odd,
$x$ and $y$ have opposite parity, so
$N\equiv1\pmod4$.
Lemma~\ref{lem:leonardo-mod-four}
gives condition~\textup{(1)}.
Moreover, the classical primitive two-square
criterion~\cite[Proposition~5]{BusenhartEtAl2021}
excludes every prime divisor congruent to
$3\pmod4$. Hence
\eqref{eq:primitive-forbidden-residues}
gives condition~\textup{(2)}.

Conversely, suppose both conditions hold.
By Lemma~\ref{lem:leonardo-mod-four},
$N\equiv1\pmod4$.
If a prime $p\equiv3\pmod4$ divided $N$,
condition~\textup{(2)} would imply
$p>\sqrt N$. Hence
\[
M=\frac Np<\sqrt N,
\qquad M\equiv3\pmod4.
\]
Thus $M$ has a prime divisor
$q\equiv3\pmod4$ with $q<\sqrt N$,
contradicting condition~\textup{(2)}
by \eqref{eq:primitive-forbidden-residues}.

Therefore every prime divisor of $N$
is congruent to $1\pmod4$.
By the classical primitive two-square
criterion, $N=x^2+y^2$ for some coprime
integers $x,y$. Since $N>1$ and
$\gcd(x,y)=1$, neither coordinate vanishes.
Taking absolute values gives the required
positive integers.
\end{proof}

\begin{corollary}
\label{cor:primitive-index-restrictions}
If $n\geq2$ and $\operatorname{Le}_n$ has a
primitive two-square representation, then
\[
\begin{gathered}
n\not\equiv2\pmod3,\qquad
n\bmod8\notin\{2,4,5\},\qquad
n\not\equiv11\pmod{16},\\
n\bmod30\notin\{12,16\},\qquad
n\bmod88\notin\{51,79\}.
\end{gathered}
\]
\end{corollary}

\begin{proof}
By Theorem~\ref{thm:primitive-index-criterion},
$n\not\equiv2\pmod3$.
Moreover, the classical primitive two-square
criterion~\cite[Proposition~5]{BusenhartEtAl2021}
shows that no prime congruent to $3\pmod4$
divides $\operatorname{Le}_n$.
In particular, the primes $3$, $7$, $31$,
and $43$ cannot divide $\operatorname{Le}_n$.
The stated index restrictions follow
from Lemma~\ref{lem:leonardo-small-primes}.
\end{proof}

\begin{example}
\label{ex:leonardo-forbidden-83}
For $p=83$, the Fibonacci recurrence gives
$\pi(83)=168$ and
$F_{20}\equiv F_{64}\equiv42\pmod{83}$.
Since
\[
\left(\frac{-11}{83}\right)=-1,
\qquad
\left(\frac{21}{83}\right)=1,
\]
and $168=2(83+1)$,
Proposition~\ref{prop:leonardo-residue-count}
gives $|\mathcal E_{83}|=2$.
Thus $\mathcal E_{83}=\{19,63\}$, and
\[
83\mid\operatorname{Le}_n
\iff n\equiv19,63\pmod{168}.
\]
As $83\equiv3\pmod4$, no term in either class
admits a primitive two-square representation.
In particular, $n=19$ satisfies all restrictions
in Corollary~\ref{cor:primitive-index-restrictions},
but $\operatorname{Le}_{19}=13529=83\cdot163$.
Thus those restrictions are not sufficient.
\end{example}

\medskip
\noindent\textit{Remark.}
Although Theorem~\ref{thm:primitive-index-criterion}
provides a finite criterion for each $n$,
the bound $p^2\leq\operatorname{Le}_n$
depends on $n$. Thus it does not give
a classification by a fixed finite set
of congruence conditions or establish
whether infinitely many Leonardo numbers
have primitive two-square representations.

The congruences in
Proposition~\ref{prop:leonardo-exact-3-7}
show that the following two infinite families
contain no sums of two integer squares,
even without a coprimality condition.

\begin{theorem}
\label{thm:leonardo-no-two-squares}
For every integer $t\geq0$, neither
$\operatorname{Le}_{8t+5}$ nor
$\operatorname{Le}_{16t+11}$ can be expressed
as a sum of two integer squares.
\end{theorem}

\begin{proof}
If a prime $p\equiv3\pmod4$ divides
$x^2+y^2$, then $p\mid x$ and $p\mid y$,
since $-1$ is not a quadratic residue
modulo $p$. Consequently,
$p^2\mid x^2+y^2$.

However, \eqref{eq:leonardo-mod9-mod49} gives
\(
\operatorname{Le}_{8t+5}\equiv6\pmod9
\text{ and }
\operatorname{Le}_{16t+11}\equiv42\pmod{49}.
\)
Taking $p=3$ and $p=7$, respectively,
gives the required contradictions.
\end{proof}

For example,
$\operatorname{Le}_{13}=753=3\cdot251$ and
$\operatorname{Le}_{27}=635621=7\cdot90803$.

Both numbers are congruent to $1\pmod4$,
yet neither is a sum of two integer squares.
Thus congruence modulo $4$ alone is not
sufficient for such a representation.

\begin{proposition}
\label{prop:leonardo-sum-difference}
Let $n\geq2$ and $x>y>0$ be integers. Then
\(
\operatorname{Le}_n=x^2+y^2,\quad
x+y,\ x-y\in\{\operatorname{Le}_j:j\geq0\}
\)
if and only if
\(
(n,x,y)\in\{(3,2,1),(7,5,4)\}.
\)
Both representations are primitive.
\end{proposition}

\begin{proof}
Suppose the conditions hold, and write
$x+y=\operatorname{Le}_m$ and
$x-y=\operatorname{Le}_k$, where
$m>k\geq0$ and $m\geq2$. Then
\begin{equation}\label{eq:leonardo-sum-difference-reduction}
2\operatorname{Le}_n
=\operatorname{Le}_m^2+\operatorname{Le}_k^2.
\end{equation}

Setting both indices equal to \(m-1\) in \cite[Theorem~2.9]{AlpKocer2021} and rearranging, we obtain
\[
\mathrm{Le}_m^2-2\mathrm{Le}_{2m-1}
=\mathrm{Le}_{m-2}^2-2\mathrm{Le}_{m-1}.
\]
Setting \(n=m-1\) in the last identity of
\cite[Theorem~2.2]{AlpKocer2021} gives
\[
\mathrm{Le}_m^2+\mathrm{Le}_{m-1}^2
=2\mathrm{Le}_{2m}-2\mathrm{Le}_{m+1}+2.
\]
By the first identity above and \eqref{eq:leonardo-fibonacci}, we have
\[
\operatorname{Le}_m^2-2\operatorname{Le}_{2m-1}
=\operatorname{Le}_{m-2}^2-2\operatorname{Le}_{m-1}
=4\bigl(F_{m-1}^2-F_{m+1}\bigr)+3.
\]
For $m\geq5$, we have $F_{m-2}<F_{m-1}$ and $F_{m-1}\geq3$. Thus
\[
F_{m+1}=2F_{m-1}+F_{m-2}
<3F_{m-1}\leq F_{m-1}^2,
\]
so $\operatorname{Le}_m^2>2\operatorname{Le}_{2m-1}$.
Since $k<m$, we have $\operatorname{Le}_k\leq\operatorname{Le}_{m-1}$.
The second identity above and $\operatorname{Le}_{m+1}>1$ give
\[
\begin{aligned}
2\operatorname{Le}_{2m-1}
&<\operatorname{Le}_m^2+\operatorname{Le}_k^2\\
&\leq\operatorname{Le}_m^2+\operatorname{Le}_{m-1}^2\\
&=2\operatorname{Le}_{2m}-2\operatorname{Le}_{m+1}+2\\
&<2\operatorname{Le}_{2m}.
\end{aligned}
\]

By \eqref{eq:leonardo-sum-difference-reduction},
the preceding inequalities imply
\[
\operatorname{Le}_{2m-1}
<\operatorname{Le}_n
<\operatorname{Le}_{2m},
\]
which is impossible since these are
consecutive Leonardo numbers.
Thus $m\in\{2,3,4\}$.

For each remaining value of $m$, we examine
$(\operatorname{Le}_m^2+\operatorname{Le}_k^2)/2$
for $0\leq k<m$:
\[
\begin{array}{c|c}
m&\text{Possible values}\\ \hline
2&5\\
3&13,\ 17\\
4&41,\ 45,\ 53
\end{array}
\]

Only $5=\operatorname{Le}_3$ and
$41=\operatorname{Le}_7$ are Leonardo numbers,
corresponding to
$(\operatorname{Le}_m,\operatorname{Le}_k)=(3,1)$
and $(9,1)$, respectively.
Solving $x+y=\operatorname{Le}_m$ and
$x-y=\operatorname{Le}_k$ gives
$(x,y)=(2,1)$ and $(5,4)$, respectively.
Hence the only possible triples are
$(n,x,y)=(3,2,1)$ and $(7,5,4)$.

Conversely,
\[
\operatorname{Le}_3=5=2^2+1^2,\qquad
\operatorname{Le}_7=41=5^2+4^2.
\]
The corresponding coordinate sums and
differences are $(3,1)$ and $(9,1)$,
respectively, all of which are Leonardo
numbers. In both representations, \(\gcd(x,y)=1\),
completing the proof.

\end{proof}

In \cite{Fine1977}, Fine used conjugacy in the modular group to prove the two-square theorem. Building on Fine’s proof, \"Ozg\"ur~\cite{Ozgur2010} gave an algorithm that takes a square root of \(-1\) modulo \(N\) and computes coprime integers \(x\) and \(y\) satisfying \(N=x^2+y^2\). We apply this algorithm to construct primitive two-square representations of Leonardo numbers.

Let $N$ be a positive integer and suppose
$u\geq0$ satisfies $u^2\equiv-1\pmod N$.
Set
\begin{equation}\label{eq:modular-two-square-seed}
q=\frac{u^2+1}{N},
\qquad
X_0=\begin{pmatrix}-u&N\\-q&u\end{pmatrix}.
\end{equation}
With
\[
R=\begin{pmatrix}0&1\\-1&0\end{pmatrix},
\qquad
T=\begin{pmatrix}1&1\\0&1\end{pmatrix},
\]
the algorithm gives a conjugating element in \(\mathrm{PSL}_2(\mathbb Z)\). Let \(B\in\mathrm{SL}_2(\mathbb Z)\) be a lift of this element, with first row \((x,y)\). Then \(X_0=\pm BRB^{-1}\). By \eqref{eq:matrix-conjugation}, the upper-right entry of \(BRB^{-1}\) is \(x^2+y^2>0\). Since the corresponding entry of \(X_0\) is \(N>0\), the sign is positive and \(N=x^2+y^2\). Finally, \(\det B=1\) implies \(\gcd(x,y)=1\).

Consider the composite Leonardo number
\begin{equation}\label{eq:leonardo97-factorization}
\begin{aligned}
N=\operatorname{Le}_{97}
&=270603704689413492097
=839784157\cdot322230066421.
\end{aligned}
\end{equation}
Put $d_1=839784157$ and
$d_2=322230066421$. These factors are
coprime, and
\[
597418^2+1=425d_1,\qquad
67024042208^2+1=13941039965d_2.
\]
The Chinese remainder theorem applied to
\[
u\equiv-597418\pmod{d_1},\qquad
u\equiv-67024042208\pmod{d_2}
\]
gives
\(
u=3220321782348066431,\
q=38323467868882946.
\) Define
\[
C_j=T^jR=
\begin{pmatrix}-j&1\\-1&0\end{pmatrix}.
\]
The modular-group algorithm produces
\begin{equation}\label{eq:leonardo97-word}
B=C_{85}C_2^{32}C_5C_2^3C_3^2
C_{239}C_5C_3^2C_5C_2T.
\end{equation}
Exact matrix multiplication gives
\begin{equation}\label{eq:leonardo97-matrix}
B=
\begin{pmatrix}
-15060604321&-6616789416\\
-179228855&-78743161
\end{pmatrix},
\end{equation}
with $\det B=1$ and $BRB^{-1}=X_0$.
Thus, by \eqref{eq:matrix-conjugation},
\begin{equation}\label{eq:leonardo97-two-squares}
\operatorname{Le}_{97}
=15060604321^2+6616789416^2.
\end{equation}
The representation is primitive since
$\det B=1$.

Table~\ref{tab:primitive-leonardo} gives one
primitive two-square representation for every
qualifying index $2\leq n\leq150$.
All identities and coprimality conditions
were verified using exact integer arithmetic.
For every omitted index, either
$\operatorname{Le}_n\equiv3\pmod4$ or
$\operatorname{Le}_n$ has a prime divisor
$p\equiv3\pmod4$.

\begin{table}[http]
\centering
\tbl{Primitive representations
$\operatorname{Le}_n=x^2+y^2$, with $0<x<y$,
for all qualifying indices $2\leq n\leq150$.}
{%
\small
\setlength{\tabcolsep}{4pt}
\begin{tabular}{@{}rrr@{\qquad}rrr@{}}
\toprule
$n$ & $x$ & $y$ & $n$ & $x$ & $y$\\
\midrule
3  & 1        & 2        & 78  & 69263285         & 155393904\\
6  & 3        & 4        & 81  & 10548291         & 350000450\\
7  & 4        & 5        & 88  & 937748669        & 1637249604\\
9  & 3        & 10       & 94  & 4778214553       & 6406991100\\
15 & 23       & 38       & 96  & 3499419583       & 12449752992\\
22 & 143      & 192      & 97  & 6616789416       & 15060604321\\
24 & 180      & 343      & 103 & 37432242949      & 58775961452\\
30 & 824      & 1419     & 111 & 183418077721     & 440994796814\\
31 & 1264     & 1661     & 118 & 653882147160     & 2489123224081\\
33 & 1197     & 3158     & 120 & 1372202633296    & 3931548642735\\
40 & 6584     & 16965    & 121 & 1738335559625    & 5003491060164\\
54 & 223835   & 478608   & 127 & 15220128630005   & 16486519822364\\
64 & 116752   & 5858475  & 145 & 1019926540122832 & 1367014292251041\\
67 & 2329091  & 11833100 & 147 & 1663976821658815 & 2201586926725874\\
70 & 13604399 & 20761584 & 150 & 746109161445021  & 5630664611661484\\
\bottomrule
\end{tabular}%
}
\label{tab:primitive-leonardo}
\end{table}
\section{Conclusion}
\label{sec:conclusion}

This paper has examined divisibility properties
and certain quadratic representations of Leonardo numbers.
The results connect Fibonacci identities,
matrix methods, and number-theoretic techniques
to describe divisibility relations and characterize
several classes of quadratic representations.
It remains open whether infinitely
many Leonardo numbers can be expressed as sums
of two positive squares with relatively prime
coordinates.

\end{document}